\documentclass[10pt,journal,letterpaper]{IEEEtran}
\usepackage[T1]{fontenc}
\usepackage{amsmath,amssymb,amsthm}
\usepackage{cite,booktabs,graphicx}
\usepackage{tikz}
\usetikzlibrary{arrows.meta,positioning}
\usepackage{microtype}
\usepackage{flushend}
\usepackage[hidelinks]{hyperref}
\hypersetup{pdftitle={Cross-Sarymsakov Conditions for Ergodicity of Nonlinear Markov Chains},pdfauthor={Shun-Pin Hsu}}
\allowdisplaybreaks[1]
\newtheorem{theorem}{Theorem}
\newtheorem{lemma}{Lemma}
\newtheorem{corollary}{Corollary}

\theoremstyle{definition}
\newtheorem{definition}{Definition}

\newtheorem{example}{Example}
\newcommand{\N}{\mathcal N}
\newcommand{\K}{\mathcal K}
\newcommand{\D}{\mathcal P(\N)}
\newcommand{\Sn}{\mathcal S_n}
\newcommand{\one}{\mathbf1}
\newcommand{\tr}{T}
\newcommand{\norm}[1]{\lVert#1\rVert_1}
\newcommand{\ov}{\operatorname{o}}
\newcommand{\rd}{d_{\mathrm r}}

\newcommand{\Lip}{\operatorname{Lip}_1}
\begin{document}
\title{Cross-Sarymsakov Conditions for Ergodicity of Nonlinear Markov Chains}
\author{Shun-Pin Hsu,~\IEEEmembership{Member,~IEEE}%
\thanks{The author is with the Department of Electrical Engineering, National Chung Hsing University, Taichung 402, Taiwan (e-mail: shsu@nchu.edu.tw).}%
\thanks{This work was supported in part by the National Science and Technology Council, Taiwan, under Grant NSTC 115-2221-E-005-087.}}
\maketitle
\begin{abstract}
This letter investigates the ergodicity of finite-state nonlinear Markov chains. We introduce a cross-Sarymsakov condition comparing the consequent sets of different transition matrices. This condition ensures that every two rows from independently selected products have a common positive column within $n-1$ steps, and the bound is sharp. Continuity gives uniform positive overlap even when the zero-nonzero patterns vary with the distribution. Based on this overlap and a multistep sensitivity bound, we establish a sufficient condition for a unique invariant distribution and convergence from every initial distribution. Strict inequality between sensitivity and overlap gives geometric convergence, whereas equality gives an inverse-linear bound. The result permits unbounded one-step sensitivity. Three control examples illustrate two-step regulation under square-root feedback, a sufficient gain bound for swarm coordination, and convergence without a common mixing subpattern.
\end{abstract}

\section{Introduction}
\IEEEPARstart{N}{onlinear} Markov chains describe stochastic systems whose transition probabilities depend on the current distribution \cite{kol10,neu23}. For a finite state space, let $\mu(k)$ be a probability row vector and consider
\begin{equation}\label{eq:intromodel}
\mu(k+1)=T(\mu(k)):=\mu(k)P_{\mu(k)}.
\end{equation}
Different initial distributions generally determine different matrix sequences. Convergence therefore depends on both the mixing of these matrices and their sensitivity to the distribution. Applications include resource-sharing populations \cite{leboudec07}, queueing and inventory systems with aggregate information \cite{light26}, and robot swarms under density feedback \cite{bandy17}. The entries of $\mu(k)$ describe population fractions in different states or regions. We seek conditions ensuring convergence to a unique limiting distribution.

Classical stochastic-product theory relates zero-nonzero patterns to convergence \cite{sar61,wolf63,sen81}. The Sarymsakov condition connects consequent sets to scrambling products and consensus \cite{xia14,xia19,hsu23}. It compares rows of the same product. Nonlinear evolution instead requires comparing rows of different products generated by different initial distributions. Nonlinear Dobrushin theory balances cross-kernel overlap against sensitivity \cite{but14}, including multistep convergence when a one-step condition fails \cite{shch22}. Other approaches use stochastic hypermatrices and higher-order coefficients \cite{sab16,fasino20}. The structural question considered here is how to establish the required overlap from the transition supports.

The main contributions are threefold. First, the proposed cross-Sarymsakov condition ensures independent-product overlap within the sharp bound $H=n-1$ when the Markov chain has $n$ states. Second, continuity and a multistep sensitivity bound give a sufficient condition for ergodicity without a finite one-step Lipschitz assumption. Third, three analytical control examples illustrate support compatibility, unbounded one-step sensitivity, and a sufficient feedback-gain bound.

The remainder of this letter is organized as follows. Section~\ref{sec:prelim} introduces the preliminaries, Section~\ref{sec:main} presents the main results, and Section~\ref{sec:examples} provides illustrative examples. Section~\ref{sec:conclusion} concludes the letter.

\section{Preliminaries}\label{sec:prelim}
\subsection{Problem Formulation}
Throughout this letter, $\one$ and $\mathbf0$ denote columns of ones and zeros of appropriate size, $e_i$ is the $i$th identity column, and $\tr$ denotes transpose. Let $n\ge2$ and $\N:=\{1,2,\ldots,n\}$. Following \cite{hsu23}, write the set of probability distribution rows as
\begin{equation}\label{eq:simplex}
\D:=\{\mu\in\mathbb R^{1\times n}:\mu\ge0,\ \mu\one=1\}.
\end{equation}
Let $\Sn$ denote the set of nonnegative matrices $A$ of order $n$ satisfying $A\one=\one$. Each $\mu\in\D$ determines a matrix $P_\mu\in\Sn$ and the map $T$ in \eqref{eq:intromodel}. A probability row $\pi$ is called an invariant distribution if
\begin{equation}\label{eq:invariant}
T(\pi)=\pi,\qquad\text{equivalently,}\quad \pi P_\pi=\pi.
\end{equation}
Ergodicity means uniqueness of $\pi$ and convergence $T^k(\mu)\to\pi$ for every $\mu\in\D$, measured by $\|v\|_1:=\sum_i|v_i|$. This definition concerns distributions rather than pathwise time averages.

For a positive integer $L$ and initial distribution $\mu$, set $\mu(t):=T^t(\mu)$ and define
\begin{equation}\label{eq:product}
Q_\mu^{(L)}:=P_{\mu(0)}P_{\mu(1)}\cdots P_{\mu(L-1)},
\qquad T^L(\mu)=\mu Q_\mu^{(L)}.
\end{equation}
The factors are ordered from left to right in time. Note that $e_i^\tr Q_\mu^{(L)}$ uses the sequence generated by $\mu$, whereas $T^L(e_i^\tr)$ uses that generated by $e_i^\tr$. Write
\begin{equation}\label{eq:image}
\K_P:=\{P_\mu:\mu\in\D\}.
\end{equation}
Let $\K^L$ denote all products of $L$ matrices from $\K$. Thus $Q_\mu^{(L)}\in\K_P^L$, although not every such product follows \eqref{eq:intromodel}.

\subsection{Consequent Sets and Sarymsakov Matrices}
For a nonnegative matrix $A=[a_{ij}]$ and a set $I\subseteq\N$, the set of one-stage consequent indices of $I$ with respect to $A$ is
\begin{equation}\label{eq:F}
F_A(I):=\{j\in\N:a_{ij}>0\text{ for some }i\in I\}.
\end{equation}
For simplicity, $F_A(i)$ represents $F_A(\{i\})$, as in \cite{hsu23}. For nonnegative matrices $A$ and $B$, we have $F_{AB}(I)=F_B(F_A(I))$, since $(AB)_{ij}>0$ if and only if $a_{ih}b_{hj}>0$ for some $h$. A stochastic matrix is called scrambling if every two rows have a common positive column. It is Sarymsakov if, for any disjoint nonempty sets $I,J\subseteq\N$, either their consequent sets intersect or $|F_A(I)\cup F_A(J)|>|I\cup J|$ \cite{xia19}.

\begin{definition}[Cross-Sarymsakov family]\label{def:cross}
A nonempty family $\K\subseteq\Sn$ is cross-Sarymsakov if every ordered pair $A,B\in\K$ satisfies
\begin{equation}\label{eq:persistence}
F_A(i)\cap F_B(i)\ne\varnothing
\qquad(i\in\N),
\end{equation}
and, for every disjoint nonempty $I,J\subseteq\N$, either
\begin{equation}\label{eq:intersection}
F_A(I)\cap F_B(J)\ne\varnothing,
\end{equation}
or
\begin{equation}\label{eq:expansion}
|F_A(I)\cup F_B(J)|>|I\cup J|.
\end{equation}
\end{definition}
When $A=B$, Definition~\ref{def:cross} reduces to the Sarymsakov condition. Condition~\eqref{eq:persistence} preserves an intersection of consequent sets under different matrices. Conditions~\eqref{eq:intersection}--\eqref{eq:expansion} ensure that disjoint sets either acquire a common index or increase their total cardinality. Adding positive entries preserves these conditions.

For comparison, consider $A=\one e_1^\tr$ and $B=\one e_2^\tr$. Both matrices are scrambling. However, $A^L=A$ and $B^L=B$, so their rows have disjoint supports for every positive integer $L$. This pair fails \eqref{eq:persistence}, showing why a condition between different matrices is required.

\subsection{Overlap and Sensitivity Coefficients}
For probability rows $p,q$, their common mass is
\begin{equation}\label{eq:commonmass}
\ov(p,q):=\sum_j\min\{p_j,q_j\},\qquad
\norm{p-q}=2[1-\ov(p,q)].
\end{equation}
In particular, $\ov(p,q)>0$ if and only if the two supports intersect. Define the row distance
\begin{equation}\label{eq:rowdistance}
\rd(A,B):=\max_i\norm{e_i^\tr(A-B)}.
\end{equation}
For the nonlinear products in \eqref{eq:product}, put
\begin{align}
\alpha_L^\star&:=\inf_{\mu,\nu\in\D}\min_{i,j}
 \ov(e_i^\tr Q_\mu^{(L)},e_j^\tr Q_\nu^{(L)}),\label{eq:alpha}\\
\lambda_L^\star&:=\sup_{\substack{\mu,\nu\in\D\\\mu\ne\nu}}
 \frac{\rd(Q_\mu^{(L)},Q_\nu^{(L)})}{\norm{\mu-\nu}}.\label{eq:lambda}
\end{align}
These coefficients measure the least overlap and greatest product sensitivity. Continuity of $P_\mu$ gives continuity of $Q_\mu^{(L)}$ and attainment in \eqref{eq:alpha}, but \eqref{eq:lambda} may still be infinite. For a map $G$, $\Lip(G)$ denotes the least $K\ge0$ satisfying $\norm{G(\mu)-G(\nu)}\le K\norm{\mu-\nu}$ for all distributions in its domain; it is infinite if no finite $K$ exists.

For a nonempty compact family $\K\subseteq\Sn$, also define
\begin{equation}\label{eq:familyalpha}
\alpha_L(\K):=\min_{U,V\in\K^L}\min_{i,j}
 \ov(e_i^\tr U,e_j^\tr V).
\end{equation}
In \eqref{eq:familyalpha}, each factor can be selected freely. In contrast, the factors of $Q_\mu^{(L)}$ follow \eqref{eq:intromodel}. Since $\{Q_\mu^{(L)}:\mu\in\D\}\subseteq\K_P^L$, the minimization in \eqref{eq:familyalpha} is over a larger set. Consequently,
\begin{equation}\label{eq:domination}
\alpha_L^\star\ge\alpha_L(\K_P)
\end{equation}
whenever $\K_P$ is compact. Throughout this letter, independently selected products mean that the two factor sequences can be chosen separately. No probabilistic independence assumption is involved.

\section{Main Results}\label{sec:main}
We now establish a sufficient condition for ergodicity. The support assumption gives finite-step overlap, and the sensitivity bound leads to convergence of the nonlinear distribution sequence.

\begin{theorem}\label{thm:main}
Consider \eqref{eq:intromodel} and let $H=n-1$. Assume that
\begin{enumerate}
\item the map $\mu\mapsto P_\mu$ is continuous on $\D$;
\item its image $\K_P$ is cross-Sarymsakov;
\item the $H$-step product sensitivity satisfies
\begin{equation}\label{eq:sufficient}
\lambda_H^\star\le\alpha_H^\star.
\end{equation}
\end{enumerate}
Then $\alpha_H^\star>0$, and \eqref{eq:intromodel} is ergodic with invariant distribution $\pi$. The following convergence bounds hold.

If $\lambda_H^\star<\alpha_H^\star$, set
\begin{equation}\label{eq:rho}
\rho=1-\alpha_H^\star+\lambda_H^\star\in[0,1).
\end{equation}
For all $\mu,\nu\in\D$, $m\ge0$, and $k\ge0$,
\begin{align}
\norm{T^{mH}(\mu)-T^{mH}(\nu)}&\le\rho^m\norm{\mu-\nu},\label{eq:blockbound}\\
\sup_{\mu\in\D}\norm{T^k(\mu)-\pi}&\le2\rho^{\lfloor k/H\rfloor}.\label{eq:geometric}
\end{align}
If $\lambda_H^\star=\alpha_H^\star$, then
\begin{equation}\label{eq:critical}
\sup_{\mu\in\D}\norm{T^k(\mu)-\pi}
 \le\frac{2}{1+\alpha_H^\star\lfloor k/H\rfloor}.
\end{equation}
Here $\rho^0=1$ also when $\rho=0$. For $H>1$, the assumptions allow $\lambda_1^\star=\infty$.
\end{theorem}

We first prove two support lemmas, then apply the multistep nonlinear Dobrushin estimate \cite{but14,shch22}.
\subsection{Finite-Step Support Overlap}
\begin{lemma}\label{lem:support}
If $\K$ is cross-Sarymsakov, then every row of $A_0\cdots A_{H-1}$ overlaps every row of $B_0\cdots B_{H-1}$ for arbitrary $A_t,B_t\in\K$.
\end{lemma}
\begin{IEEEproof}
For initial row indices $i,j$, define
\begin{equation}\label{eq:sets}
I_0=\{i\},\quad J_0=\{j\},\quad
I_{t+1}=F_{A_t}(I_t),\quad J_{t+1}=F_{B_t}(J_t).
\end{equation}
Since all factors are stochastic, these sets are nonempty. Suppose $a\in I_t\cap J_t$. By \eqref{eq:persistence}, $F_{A_t}(a)\cap F_{B_t}(a)$ is nonempty and is contained in $I_{t+1}\cap J_{t+1}$. It follows that the consequent sets remain intersecting once they have a common index.

Now suppose $i\ne j$. If the sets are disjoint at both times $t$ and $t+1$, then \eqref{eq:expansion} gives
\[
|I_{t+1}\cup J_{t+1}|\ge |I_t\cup J_t|+1.
\]
If $I_H$ and $J_H$ were disjoint, all preceding pairs would also be disjoint. Since $|I_0\cup J_0|=2$, repeated application of this inequality would give $|I_H\cup J_H|\ge2+H=n+1$, a contradiction. Thus $I_H\cap J_H\ne\varnothing$. If $i=j$, the initial sets already intersect and the first argument applies. This also covers $n=2$, for which $H=1$.

For $H\ge2$, the entries of the product satisfy
\begin{equation}\label{eq:pathsum}
(A_0\cdots A_{H-1})_{i\ell}
=\sum_{i_1,\ldots,i_{H-1}}\prod_{t=0}^{H-1}(A_t)_{i_t i_{t+1}},
\end{equation}
where $i_0=i$ and $i_H=\ell$. Every summand is nonnegative. Hence the entry is positive if and only if at least one path from $i$ to $\ell$ has positive weight. Therefore $I_H$ and $J_H$ are the supports of the two product rows. Their intersection proves the result. For $H=1$, the conclusion follows directly from Definition~\ref{def:cross}.
\end{IEEEproof}
The lemma applies to any two nonlinear trajectories because their factor sequences are admissible. This support argument requires neither continuity nor a lower bound on positive entries.

\subsection{Uniform Positive Overlap}
\begin{lemma}\label{lem:uniform}
Under assumptions 1 and 2 of Theorem~\ref{thm:main},
\begin{equation}\label{eq:positive}
0<\alpha_H(\K_P)\le\alpha_H^\star\le1.
\end{equation}
\end{lemma}
\begin{IEEEproof}
Since $\D$ is compact and $\mu\mapsto P_\mu$ is continuous, $\K_P$ is compact. For fixed $i,j\in\N$, define
\begin{multline}\label{eq:gij}
g_{ij}(A_0,\ldots,A_{H-1},B_0,\ldots,B_{H-1})\\
=\sum_\ell\min\{(A_0\cdots A_{H-1})_{i\ell},
(B_0\cdots B_{H-1})_{j\ell}\}.
\end{multline}
The function $g_{ij}$ is continuous in its $2H$ factors, because matrix multiplication, scalar minima, and finite sums are continuous. By Lemma~\ref{lem:support}, $g_{ij}$ is positive at every point of the compact product set. It therefore attains a positive minimum. Taking the minimum over all $n^2$ row pairs gives $\alpha_H(\K_P)>0$. Applying \eqref{eq:domination} completes the proof.
\end{IEEEproof}
The common column may vary with the products. Individual entries may become zero as the distribution changes, while the product overlap remains uniformly positive.

\subsection{Convergence of the Distribution}
\begin{IEEEproof}[Proof of Theorem~\ref{thm:main}]
By Lemma~\ref{lem:uniform}, $a:=\alpha_H^\star>0$. Let $\lambda:=\lambda_H^\star$, which is finite by the third assumption. For any $\mu,\nu\in\D$, define $d:=\norm{\mu-\nu}$, $w_i:=\min\{\mu_i,\nu_i\}$, $A:=Q_\mu^{(H)}$, and $B:=Q_\nu^{(H)}$. It suffices to consider $d>0$. Using $\min\{\mu_i,\nu_i\}=(\mu_i+\nu_i-|\mu_i-\nu_i|)/2$, we have
\[
w\one=1-d/2,\qquad
(\mu-w)\one=(\nu-w)\one=d/2.
\]
We can write the difference as
\begin{equation}\label{eq:decomposition}
\norm{\mu A-\nu B}
\le\norm{w(A-B)}+\norm{(\mu-w)A-(\nu-w)B}.
\end{equation}
Since $w$ is nonnegative, the triangle inequality gives
\[
\norm{w(A-B)}\le\sum_iw_i\norm{e_i^\tr(A-B)}
\le(w\one)\rd(A,B).
\]
The definition of $\lambda$ then implies
\begin{equation}\label{eq:commonpart}
\norm{w(A-B)}\le(1-d/2)\lambda d.
\end{equation}
To estimate the second term, define the probability rows
$p=2(\mu-w)/d$ and $q=2(\nu-w)/d$. Every row of $A$ has common mass at least $a$ with every row of $B$. Convexity of the norm and \eqref{eq:commonmass} imply
\begin{align}
\norm{pA-qB}
&=\left\|\sum_{i,j}p_iq_j(e_i^\tr A-e_j^\tr B)\right\|_1\nonumber\\
&\le\sum_{i,j}p_iq_j\,2(1-a)=2(1-a).\label{eq:residual}
\end{align}
Combining \eqref{eq:decomposition}--\eqref{eq:residual} yields
\begin{equation}\label{eq:key}
\norm{T^H(\mu)-T^H(\nu)}
\le[1-a+\lambda(1-d/2)]d.
\end{equation}
This gives the finite-state form of the multistep nonlinear Dobrushin estimate in \cite{shch22}.

If $\lambda<a$, then $\rho=1-a+\lambda<1$. By \eqref{eq:key}, $T^H$ is a contraction on the complete set $\D$ and has a unique fixed point $\pi$ by Banach's theorem. Since
\[
T^H(T\pi)=T(T^H\pi)=T\pi,
\]
$T\pi$ is also a fixed point of $T^H$. Uniqueness therefore gives $T\pi=\pi$. Every invariant distribution of $T$ is fixed by $T^H$, so $\pi$ is the unique invariant distribution of $T$. Repeated application of \eqref{eq:key} proves \eqref{eq:blockbound}.

For an arbitrary time $k$, write $k=mH+r$, where $0\le r<H$. Since $T$ is time independent, $T^k=(T^H)^m\circ T^r$. It follows that
\begin{equation}\label{eq:remainder}
\norm{T^k(\mu)-\pi}
\le\rho^m\norm{T^r(\mu)-\pi}\le2\rho^m,
\end{equation}
which proves \eqref{eq:geometric}. The last inequality uses $\norm{\eta-\pi}\le2$ for every probability row $\eta$. Thus a Lipschitz estimate for the first $r$ steps is unnecessary. If $\rho=0$, $T^H$ is constant and every initial distribution reaches $\pi$ after $H$ steps.

Now consider $\lambda=a$. Continuity gives an invariant distribution $\pi$ by Brouwer's theorem. If two distinct invariant distributions had distance $d>0$, then \eqref{eq:key} would give $d\le(1-ad/2)d<d$, a contradiction. Hence $\pi$ is unique. At times $mH$, \eqref{eq:key} gives
\begin{equation}\label{eq:criticalrecurrence}
d_{m+1}\le d_m(1-ad_m/2),\qquad
d_m=\norm{T^{mH}(\xi)-\pi}.
\end{equation}
If $d_m=0$, then all later distances are zero. The same conclusion holds after the next step if $ad_m/2=1$. Otherwise, using $1/(1-t)\ge1+t$ for $0\le t<1$, we obtain
\[
\frac1{d_{m+1}}\ge\frac1{d_m}+\frac a2,
\qquad
 d_m\le\frac{2}{2/d_0+am}.
\]
For $k=mH+r$, take $\xi=T^r(\mu)$ and apply $d_0\le2$. This proves \eqref{eq:critical}. The conclusion also holds when $d_0=0$.
\end{IEEEproof}

In the equality case, the same argument gives, for $d_0=\norm{\mu-\nu}>0$,
\begin{equation}\label{eq:criticalpair}
\norm{T^{mH}(\mu)-T^{mH}(\nu)}
\le\frac{2d_0}{2+am d_0}.
\end{equation}
Thus any two distribution sequences approach one another. Convergence also excludes nonconstant periodic distribution sequences.

\subsection{Other Product Lengths and Sharpness}
\begin{corollary}\label{cor:bounds}
Suppose $\mu\mapsto P_\mu$ is continuous. For some $L\ge1$, let
\begin{equation}\label{eq:bounds}
0<b\le\alpha_L^\star,\qquad
\rd(Q_\mu^{(L)},Q_\nu^{(L)})\le\ell\norm{\mu-\nu}.
\end{equation}
If $0\le\ell<b$, the chain has a unique invariant distribution and
\begin{equation}\label{eq:boundversion}
\norm{T^k(\mu)-\pi}\le2(1-b+\ell)^{\lfloor k/L\rfloor}.
\end{equation}
If $\ell=b$, the bound is $2/(1+b\lfloor k/L\rfloor)$.
\end{corollary}
\begin{IEEEproof}
Repeat \eqref{eq:commonpart}--\eqref{eq:key} with $H=L$, $a=b$, and $\lambda=\ell$, and apply the same fixed-point and remainder arguments.
\end{IEEEproof}
The cross-Sarymsakov condition ensures overlap at $H=n-1$. For a particular family, direct multiplication may establish overlap at a smaller $L$. By \eqref{eq:domination}, any positive lower bound on $\alpha_L(\K_P)$ can be used as $b$ in \eqref{eq:bounds}.

To show that the bound $H=n-1$ is sharp, let $S_{11}=1$ and $S_{i,i-1}=S_{ii}=1/2$ for $2\le i\le n$, with all other entries zero. Every set is contained in its consequent set. If two disjoint consequent sets did not strictly expand, both input sets would be closed under predecessors. Both would then contain state one, a contradiction. Hence $S$ is Sarymsakov. The first and last rows of $S^k$ have disjoint supports for $k<n-1$, whereas all rows have a positive first entry at $k=n-1$. The constant family $\{S\}$ attains the stated bound.

\subsection{Comparison With Existing Conditions}\label{subsec:comparison}
Using the present normalization, \cite[Thm.~2.2]{but14} requires positive one-step cross overlap and a one-step sensitivity no greater than that overlap. The multistep theorem in the author version of \cite[Thm.~1, (5)]{shch22} also requires
\begin{equation}\label{eq:oldregularity}
\rd(P_\mu,P_\nu)\le\lambda_1\norm{\mu-\nu},\qquad
\lambda_1<\infty.
\end{equation}
The corresponding estimate at intermediate times contains $(1+\lambda_1)^r$ and is proportional to the initial distance. In \eqref{eq:remainder}, we instead use the diameter of $\D$ after the first $r$ steps. The resulting bound is uniform over the initial distribution and applies to continuous kernels even when \eqref{eq:oldregularity} is unavailable. It bounds the absolute error rather than the one-step amplification of the initial error.

The support condition establishes overlap, while the regularity comparison concerns one-step sensitivity.
Example~\ref{ex:sqrt} in Section~\ref{sec:examples} illustrates this result for a nonlinear Markov chain with unbounded one-step sensitivity.
Its $L$-step sampled kernel also satisfies the nonlinear Dobrushin condition of \cite{but14}. The support theorem supplies a finite product length, and \eqref{eq:remainder} treats the intermediate times using continuity.

For comparison, define the Dobrushin coefficient $\delta(A):=\frac12\max_{i,j}\norm{e_i^\tr A-e_j^\tr A}$ and let $c_L:=\sup_\mu\delta(Q_\mu^{(L)})$. The decomposition
\[
T^L(\mu)-T^L(\nu)=(\mu-\nu)Q_\mu^{(L)}+
\nu(Q_\mu^{(L)}-Q_\nu^{(L)})
\]
and the Dobrushin inequality \cite{sen81} give $\Lip(T^L)\le c_L+\lambda_L^\star$, with $c_L\le1-\alpha_L^\star$. The cross-product estimate gives the additional term $-\lambda d^2/2$ in \eqref{eq:key}, which is also used to obtain the equality-case bound.

\section{Illustrative Examples}\label{sec:examples}
The following examples illustrate the proposed ergodicity conditions and their applications to population-based control systems.
\subsection{Three-Zone Regulation}
\begin{example}\label{ex:sqrt}
Consider agents distributed among three zones, and write $\mu=[\mu_1\ \mu_2\ \mu_3]$. The desired distribution is $\pi_{\rm d}=[1/4\ 1/4\ 1/2]$. Let $P_\mu=P(u(\mu))$, where $u(\mu)=\sqrt{\mu_3}$ and
\begin{equation}\label{eq:sqrtP}
P(u)=\begin{bmatrix}
(1+u)/4&(1+u)/4&(1-u)/2\\
(1-u)/4&(1-u)/4&(1+u)/2\\
1/4&1/4&1/2
\end{bmatrix}.
\end{equation}
The input biases zones one and two in opposite directions. The first two entries of each row are equal. The matrix is stochastic for $0\le u\le1$, and the continuous kernel image is the segment joining $P(0)$ and $P(1)$.

When $u<1$, all entries are positive. At $u=1$, the row supports are $\{1,2\}$, $\{3\}$, and $\{1,2,3\}$. For disjoint nonempty input sets, the only disjoint consequent sets are generated by $\{1\}$ and $\{2\}$, in either order. Their union has three elements rather than two. Therefore $P(1)$ is Sarymsakov. Since every $P(u)$ contains this support, the family is cross-Sarymsakov. None of the states is absorbing.

The resulting distribution map is
\begin{equation}\label{eq:sqrtT}
T(\mu)=\pi_{\rm d}+
\sqrt{\mu_3}(\mu_1-\mu_2)[1/4\ 1/4\ {-1/2}].
\end{equation}
The first two entries of $T(\mu)$ are equal. Moreover, direct multiplication gives
\begin{equation}\label{eq:resetproduct}
P(u)P(v)=\one\pi_{\rm d}\qquad(0\le u,v\le1).
\end{equation}
To verify this identity, write $P(u)=J+uN$, where $J=\one\pi_{\rm d}$ and $N=[1\ {-1}\ 0]^\tr[1/4\ 1/4\ {-1/2}]$. We have $J^2=J$ and $JN=NJ=N^2=0$, which give \eqref{eq:resetproduct}. Consequently,
\begin{equation}\label{eq:sqrtcoeff}
\alpha_1^\star=0,\qquad \alpha_2^\star=1,\qquad
\lambda_2^\star=0,\qquad T^2(\mu)=\pi_{\rm d}.
\end{equation}
Here $\alpha_1^\star=0$ follows from rows one and two at $u=1$. Since $\pi_{\rm d}P(u)=\pi_{\rm d}$, Theorem~\ref{thm:main} gives uniqueness and exact regulation within two steps, as shown in Fig.~\ref{fig:reset}.

\begin{figure}[t]
\centering
% Exact state-reduction diagram for the square-root feedback example.
\begin{tikzpicture}[>=Stealth,node distance=4mm, every node/.style={font=\footnotesize},box/.style={draw,rounded corners=1pt,align=center,minimum height=8mm,inner sep=4pt}]
\node[box,minimum width=28mm] (init) {Initial distribution\\$\mu=[\mu_1\ \mu_2\ \mu_3]$};
\node[box,right=8mm of init,minimum width=38mm] (equal) {$T(\mu)=[s\ s\ 1-2s]$\\Equal mass in zones 1 and 2};
\node[box,below=10mm of equal,minimum width=38mm] (target) {$T^2(\mu)=\pi_{\rm d}$\\$[1/4\ 1/4\ 1/2]$};
\draw[->] (init) -- node[above] {$T$} (equal);
\draw[->] (equal) -- node[right] {$T$} (target);
\draw[->] (init.south) |- node[pos=0.28,left,align=center] {Two-step\\regulation} (target.west);
\end{tikzpicture}
\caption{Distribution evolution in Example~\ref{ex:sqrt}. The first transition gives equal masses in zones one and two, and the second reaches the desired distribution.}
\label{fig:reset}
\end{figure}
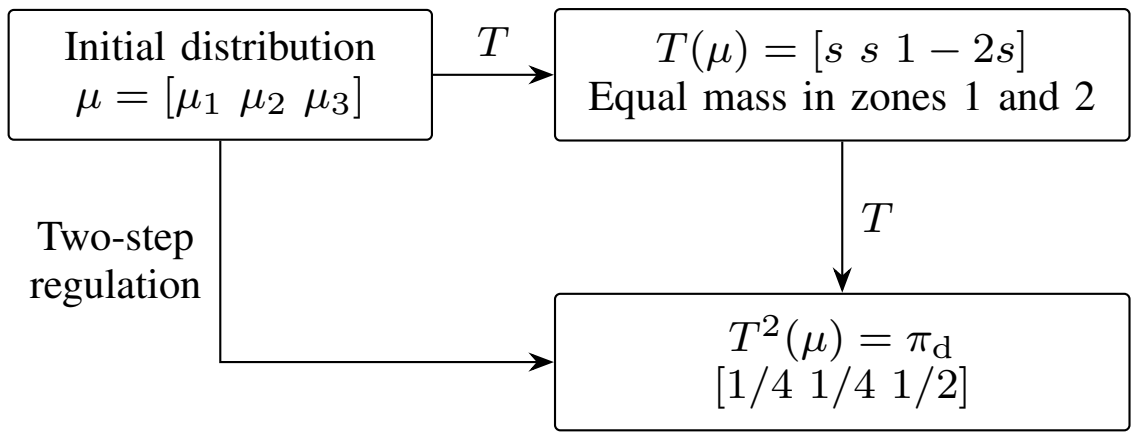

Now consider the one-step sensitivity. Let $\nu=[1\ 0\ 0]$ and $\mu_h=[1-h\ 0\ h]$, where $h\downarrow0$. Since $\norm{\mu_h-\nu}=2h$, we obtain
\begin{equation}\label{eq:sqrtinfinite}
\frac{\rd(P_{\mu_h},P_\nu)}{\norm{\mu_h-\nu}}
=\frac{1}{2\sqrt h}\longrightarrow\infty.
\end{equation}
Thus $\lambda_1^\star=\infty$. The distribution map also has unbounded one-step sensitivity, since \eqref{eq:sqrtT} implies
\begin{equation}\label{eq:mapinfinite}
\frac{\norm{T(\mu_h)-T(\nu)}}{\norm{\mu_h-\nu}}
=\frac{1-h}{2\sqrt h}\longrightarrow\infty.
\end{equation}
The example has zero one-step overlap and fails \eqref{eq:oldregularity}, so the directly stated hypotheses of \cite{but14,shch22} are unavailable. Its two-step coefficients satisfy Theorem~\ref{thm:main}. The matrices share a Sarymsakov subpattern; Example~\ref{ex:structural} addresses the separate question of overlap without a common mixing pattern.

\end{example}

\subsection{Swarm Regulation on a Directed Ring}
\begin{figure}[t]
\centering
\includegraphics[width=\columnwidth]{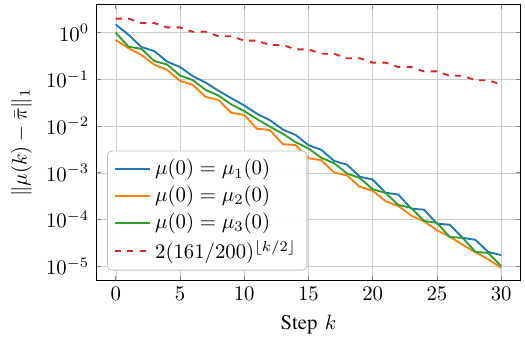}
\caption{Distances to the desired distribution in Example~\ref{ex:swarm}, with $\gamma=1/20$. The solid curves correspond to three initial distributions for comparison: $\mu_1(0)=e_1^\tr$, $\mu_2(0)=[0.6\ 0.25\ 0.1\ 0.05]$, and $\mu_3(0)=[0.5\ 0.5\ 0\ 0]$. The dashed curve is the bound in \eqref{eq:swarmrate}.}
\label{fig:swarm}
\end{figure}

\begin{example}\label{ex:swarm}
Consider four regions on a directed ring. A robot may stay, move forward, or move to the opposite region. Following the density-feedback setting of \cite{bandy17}, let
\begin{equation}\label{eq:swarmfeedback}
u_i(\mu)=\gamma[\mu_i-\mu_{i+2}]_+,\qquad
0<\gamma<1/2,
\end{equation}
where indices are modulo four and $[a]_+=\max\{a,0\}$. The routing matrix is
\begin{equation}\label{eq:swarmP}
P_\mu=\begin{bmatrix}
1/2-u_1&1/2&u_1&0\\
0&1/2-u_2&1/2&u_2\\
u_3&0&1/2-u_3&1/2\\
1/2&u_4&0&1/2-u_4
\end{bmatrix}.
\end{equation}
The opposite-region route is active only from the more crowded region. At $\bar\pi=\one^\tr/4$, all $u_i$ vanish and $P_{\bar\pi}$ is doubly stochastic. Thus $T(\bar\pi)=\bar\pi$.

Every matrix contains the directed-ring edges and all self-loops. For a nonempty proper set $I$, these edges give the consequent set $I\cup(I+1)$, whose cardinality is at least $|I|+1$. Thus disjoint cross consequent sets either intersect or strictly expand their union. The common self-loops ensure \eqref{eq:persistence}, so the family is cross-Sarymsakov. However, rows one and three of $P_{\bar\pi}$ have disjoint supports, giving $\alpha_1^\star=0$.

Let $\varepsilon:=1/2-\gamma$. Every self-loop and directed-ring edge has weight at least $\varepsilon$. In two steps, each row reaches three consecutive regions, with a product entry of at least $\varepsilon^2$ at each. Any two such sets have at least two common regions. The same argument applies to different factor sequences, and hence
\begin{equation}\label{eq:swarmalpha}
\alpha_2^\star\ge\alpha_2(\K_P)\ge2(1/2-\gamma)^2.
\end{equation}
Only two entries in each row depend on $u_i$. Using $|[a]_+-[b]_+|\le|a-b|$, we have
\[
\rd(P_\mu,P_\nu)\le2\gamma\norm{\mu-\nu},\qquad
\Lip(T)\le1+2\gamma.
\]
The identity
\[
Q_\mu^{(2)}-Q_\nu^{(2)}=(P_\mu-P_\nu)P_{T\mu}
+P_\nu(P_{T\mu}-P_{T\nu})
\]
gives $\lambda_2^\star\le4\gamma+4\gamma^2$. Indeed, left multiplication by a stochastic matrix forms convex combinations of rows, and right multiplication does not increase their $\ell_1$ norms. Applying Corollary~\ref{cor:bounds} at $L=2$, we obtain the sufficient gain condition
\begin{equation}\label{eq:swarmgain}
0<\gamma<\frac{\sqrt{10}-3}{2}.
\end{equation}
At $\gamma=1/20$, the overlap lower bound is $81/200$ and the sensitivity upper bound is $21/100$, yielding
\begin{equation}\label{eq:swarmrate}
\norm{T^k(\mu)-\bar\pi}\le2(161/200)^{\lfloor k/2\rfloor}.
\end{equation}
Figure~\ref{fig:swarm} compares numerical errors with \eqref{eq:swarmrate}. The gain bound is sufficient and may be conservative. The one-step condition of \cite{but14} is unavailable, while the multistep conditions of \cite{shch22} hold. This example gives a feedback-design interpretation of the support and sensitivity estimates.
\end{example}

\subsection{Routing Without a Common Mixing Subpattern}
\begin{example}\label{ex:structural}
Let $\mu=[x\ y\ z]$, $\beta=1/10$, and $a=1-\beta$. Consider the polynomial routing input $u=\phi(\mu):=z(1-y)$ and the transition matrix
\begin{equation}\label{eq:polyP}
P(u)=\begin{bmatrix}0&1&0\\a&\beta u&\beta(1-u)\\a&\beta&0\end{bmatrix},
\qquad 0\le u\le1.
\end{equation}
The input divides probability $\beta$ between states two and three. Since $\phi([1-z\ 0\ z])=z$, all $u\in[0,1]$ occur. Let $B^0,B^1$ be the endpoint support patterns. Same-index rows meet in columns $2,1,1$. The disjoint input pairs with disjoint cross images are
\[
\begin{array}{c|l}
(B^0,B^0)&(\{1\},\{2\}),\ (\{2\},\{1\})\\
(B^0,B^1)&(\{2\},\{1\})\\
(B^1,B^0)&(\{1\},\{2\});
\end{array}
\]
No such input pair exists for $(B^1,B^1)$. Each listed pair has an output union of cardinality three. The supports for $0<u<1$ contain both endpoint supports, so the family is cross-Sarymsakov. On the other hand,
\begin{equation}\label{eq:polysupport}
B^0\wedge B^1=\begin{bmatrix}0&1&0\\1&0&0\\1&1&0\end{bmatrix}.
\end{equation}
Any stochastic matrix supported on \eqref{eq:polysupport} makes states one and two alternate deterministically. Their rows remain disjoint under every power, excluding a common stochastic subpattern with a scrambling power.

The distribution map is
\[
T(\mu)=\bigl[a(1-x)\quad x+\beta y\phi+\beta z\quad \beta y(1-\phi)\bigr].
\]
For independent $u,v$, direct multiplication gives
\begin{equation}\label{eq:polyproduct}
P(u)P(v)=\begin{bmatrix}
a&\beta v&\beta(1-v)\\
\beta a&a+\beta^2(1-u+uv)&\beta^2u(1-v)\\
\beta a&a+\beta^2v&\beta^2(1-v)
\end{bmatrix}.
\end{equation}
All first-column entries are at least $\beta a$. Rows one and two of $P(0)^2$ attain this overlap, and that product occurs along the trajectory from $e_1^\tr$. Hence $\alpha_1^\star=0$ and $\alpha_2^\star=9/100$.

To estimate the sensitivity, let $d:=\norm{\mu-\nu}$ and $v=\psi(\mu):=\phi(T\mu)$. Write $\Delta f=f(\mu)-f(\nu)$ and let $y^+,z^+$ denote the second and third entries of $T(\mu)$. Each coordinate difference of two probability rows is at most $d/2$. It follows that
\[
|\Delta\phi|\le d,\quad |\Delta z^+|\le\tfrac32\beta d,
\quad |\Delta y^+|\le(\tfrac12+2\beta)d.
\]
Since $z^+\le\beta$, we obtain $|\Delta\psi|\le2\beta(1+\beta)d$. In each row of \eqref{eq:polyproduct}, the same variable scalar appears in two entries with opposite signs. The row-sensitivity bounds are therefore
\[
4\beta^2(1+\beta),\quad
2\beta^2[1+2\beta(1+\beta)],\quad
4\beta^3(1+\beta),
\]
times $d$. At $\beta=1/10$ the first is largest, so
\begin{equation}\label{eq:polybound}
\lambda_2^\star\le\frac{11}{250}<\frac9{100},\qquad
\rho_2\le\frac{477}{500}.
\end{equation}
The positive invariant distribution is $\pi\approx[0.4737\ 0.4795\ 0.0468]$. The multistep condition of \cite{shch22} applies, since the polynomial feedback has finite one-step sensitivity. Here the proposed support condition establishes overlap without a common mixing subpattern.
\end{example}

\begin{table}[t]
\centering
\caption{Comparison of the stated convergence conditions. Theorem~1 in the author version of \cite{shch22} is used for the multistep comparison.}
\label{tab:comparison}
\begin{tabular}{@{}lccc@{}}
\toprule
Example & $\alpha_1^\star$ & \cite{but14}, Thm.~2.2 & \cite{shch22}, Thm.~1\\
\midrule
\ref{ex:sqrt}: square-root & $0$ & No & No: $\lambda_1^\star=\infty$\\
\ref{ex:swarm}: swarm & $0$ & No & Yes, $L=2$\\
\ref{ex:structural}: routing & $0$ & No & Yes, $L=2$\\
\bottomrule
\end{tabular}
\end{table}
Table~\ref{tab:comparison} summarizes the directly stated tests. All examples satisfy our theorem or corollary. The two-step sampled kernel of Example~\ref{ex:sqrt} also satisfies \cite{but14}; see Section~\ref{subsec:comparison}.

\subsection{The Role of the Sensitivity Bound}
For $\mu_x=[x\ 1-x]$, let both rows of $P_{\mu_x}$ be $[f(x)\ 1-f(x)]$, where
\[
f(x)=x-(x-\tfrac14)(x-\tfrac12)(x-\tfrac34).
\]
Since $f'(x)=17/16-3(x-1/2)^2\ge5/16$, every entry is at least $3/32$. The support is complete and cross-Sarymsakov. Nevertheless, the three roots of $f(x)=x$ give distinct invariant distributions. Here $\alpha_1^\star=3/16$ and $\lambda_1^\star=17/16$. This illustrates the distinction between overlap and sensitivity in \cite{but14}. Complete support ensures overlap, but the larger sensitivity permits several invariant distributions. Thus continuity and the cross-Sarymsakov condition alone do not imply ergodicity.

To illustrate the equality case, give both rows the value $[g(x)\ 1-g(x)]$, where $g(x)=(1+x^2)/3$. Then $\alpha_1^\star=\lambda_1^\star=2/3$ and the invariant distribution is $[x_\star\ 1-x_\star]$, with $x_\star=(3-\sqrt5)/2$. Theorem~\ref{thm:main} gives the bound $2/(1+2k/3)$. Direct differentiation also gives the sharper bound $2(2/3)^k$. This equality case is covered by the conditions in \cite{but14,shch22}.

\section{Conclusion}\label{sec:conclusion}
This letter has established cross-Sarymsakov conditions for nonlinear Markov chain ergodicity. The support condition gives a sharp bound of $n-1$ steps for cross-product overlap. Continuity and multistep sensitivity then yield a unique invariant distribution and uniform convergence, including under unbounded one-step sensitivity. The examples illustrate population regulation, swarm control, and mixing without a common support subpattern. Further work may consider weaker support conditions and sharper overlap estimates.

\bibliographystyle{IEEEtran}
\bibliography{cross_sarymsakov}

@book{kol10,
  author = {Kolokoltsov, Vassili N.},
  title = {Nonlinear {Markov} Processes and Kinetic Equations},
  series = {Cambridge Tracts in Mathematics},
  volume = {182},
  publisher = {Cambridge University Press},
  address = {Cambridge, U.K.},
  year = {2010}
}

@article{but14,
  author = {Butkovsky, Oleg A.},
  title = {On Ergodic Properties of Nonlinear {Markov} Chains and Stochastic {McKean--Vlasov} Equations},
  journal = {Theory Probab. Appl.},
  volume = {58}, number = {4}, pages = {661--674}, year = {2014},
  doi = {10.1137/S0040585X97986825}
}

@article{neu23,
  author = {Neumann, Berenice Anne},
  title = {Nonlinear {Markov} Chains with Finite State Space: Invariant Distributions and Long-Term Behaviour},
  journal = {J. Appl. Probab.},
  volume = {60}, number = {1}, pages = {30--44}, year = {2023},
  doi = {10.1017/jpr.2022.23}
}

@article{shch22,
  author = {Shchegolev, Aleksandr A.},
  title = {A New Rate of Convergence Estimate for Homogeneous Discrete-Time Nonlinear {Markov} Chains},
  journal = {Random Oper. Stoch. Equ.},
  volume = {30}, number = {3}, pages = {205--213}, year = {2022},
  doi = {10.1515/rose-2022-2084},
}

@book{sen81,
  author = {Seneta, Eugene},
  title = {Non-Negative Matrices and {Markov} Chains},
  edition = {2nd}, publisher = {Springer-Verlag},
  address = {New York, NY, USA}, year = {1981}
}

@article{xia14,
  author = {Xia, Weiguo and Cao, Ming},
  title = {{Sarymsakov} Matrices and Asynchronous Implementation of Distributed Coordination Algorithms},
  journal = {IEEE Trans. Autom. Control},
  volume = {59}, number = {8}, pages = {2228--2233}, year = {2014},
  doi = {10.1109/TAC.2014.2301571}
}

@article{xia19,
  author = {Xia, Weiguo and Liu, Ji and Cao, Ming and Johansson, Karl Henrik and Ba{\c s}ar, Tamer},
  title = {Generalized {Sarymsakov} Matrices},
  journal = {IEEE Trans. Autom. Control},
  volume = {64}, number = {8}, pages = {3085--3100}, year = {2019},
  doi = {10.1109/TAC.2018.2878476}
}

@article{hsu23,
  author = {Hsu, Shun-Pin},
  title = {Consensus Sets Based on {Sarymsakov} Matrices},
  journal = {IEEE Control Syst. Lett.},
  volume = {7}, pages = {3397--3402}, year = {2023},
  doi = {10.1109/LCSYS.2023.3332198}
}

@article{sar61,
 author={Sarymsakov, Tashmukhamed A.},
 title={Inhomogeneous {Markov} Chains},
 journal={Theory Probab. Appl.},
 volume={6}, number={2}, pages={178--185}, year={1961},
 doi={10.1137/1106022}
}

@article{wolf63,
 author={Wolfowitz, Jacob},
 title={Products of Indecomposable, Aperiodic, Stochastic Matrices},
 journal={Proc. Amer. Math. Soc.},
 volume={14}, number={5}, pages={733--737}, year={1963},
 doi={10.1090/S0002-9939-1963-0154756-3}
}

@article{sab16,
 author={Saburov, Mansoor},
 title={Ergodicity of Nonlinear {Markov} Operators on the Finite Dimensional Space},
 journal={Nonlinear Anal.},
 volume={143}, pages={105--119}, year={2016},
 doi={10.1016/j.na.2016.05.006}
}

@article{fasino20,
 author={Fasino, Dario and Tudisco, Francesco},
 title={Ergodicity Coefficients for Higher-Order Stochastic Processes},
 journal={SIAM J. Math. Data Sci.},
 volume={2}, number={3}, pages={740--769}, year={2020},
 doi={10.1137/19M1285214}
}

@inproceedings{leboudec07,
  author = {Le Boudec, Jean-Yves and McDonald, David and Mundinger, Jochen},
  title = {A Generic Mean Field Convergence Result for Systems of Interacting Objects},
  booktitle = {Proc. 4th Int. Conf. Quantitative Evaluation of Systems (QEST)},
  pages = {3--18}, year = {2007},
  doi = {10.1109/QEST.2007.8}
}

@article{bandy17,
  author = {Bandyopadhyay, Saptarshi and Chung, Soon-Jo and Hadaegh, Fred Y.},
  title = {Probabilistic and Distributed Control of a Large-Scale Swarm of Autonomous Agents},
  journal = {IEEE Trans. Robot.},
  volume = {33}, number = {5}, pages = {1103--1123}, year = {2017},
  doi = {10.1109/TRO.2017.2705044}
}

@article{light26,
  author = {Light, Bar},
  title = {Invariant Distributions in Nonlinear {Markov} Chains with Aggregators: Theory, Computation, and Applications},
  journal = {Oper. Res.},
  volume = {74}, number = {5}, pages = {2694--2707}, year = {2026},
  doi = {10.1287/opre.2024.1547}
}
\end{document}